\documentclass[12pt,a4paper,reqno]{amsart}
\usepackage[top=40mm, bottom=35mm, left=30mm, right=30mm]{geometry}
\usepackage{mathptmx}
\usepackage{graphicx}
\usepackage{amsthm}
\usepackage{amssymb}
\usepackage{tcolorbox}
\usepackage{color,xcolor}
\usepackage[colorlinks=true,citecolor=blue,backref]{hyperref}
\usepackage[all,cmtip]{xy}
\usepackage[mathlines]{lineno}
\usepackage{enumitem}
\usepackage{microtype}
\usepackage{tikz}
\usepackage{tikz-cd}
\usepackage{diagbox}

\newtheorem{theorem}{Theorem}[section]
\newtheorem{lemma}[theorem]{Lemma}

\theoremstyle{definition}

\newtheorem{cor}[theorem]{Corollary}

\newtheorem{prop}[theorem]{Proposition}
\numberwithin{equation}{section}

\newcommand{\Z}{{\mathbb{Z}}}
\newcommand{\N}{{\mathbb{N}}}

\def \id {{\rm id}}

\title{Quasi-Disjointness, products of PI systems and Multiply minimal points}

\author{Zhuowen Guo}
\address{$^{1,2,4}$School of Mathematical Sciences, University of Science and Technology of China, Hefei, Anhui, 230026, P.R. China}
\email{guozw0920@mail.ustc.edu.cn}
\author{Jiahao Qiu}
\email{qiujh@mail.ustc.edu.cn}
\author{Hui Xu}
\address{Department of Mathematics, Shanghai Normal University, Shanghai, 200234, CHINA}
\email{huixu@shnu.edu.cn}
\author{Xiangdong Ye}
\email{yexd@ustc.edu.cn}


\begin{document}
\begin{abstract}



We show that quasi-disjointness and strong quasi-disjointness coincide for minimal dynamical systems. As an application, every minimal subsystem of a finite product of minimal PI systems is PI. Moreover, the product of finitely many minimal PI systems with an arbitrary minimal system admits a residual set of minimal points.

For each minimal PI system $(X,T)$ and integer $k \ge 1$, the minimal points of the system $T \times T^2 \times \cdots \times T^k$ form a residual subset of the orbit closure of the diagonal in $X^k$. This implies that the set of multiply minimal points is residual in $X$ for minimal PI systems, affirmatively answering a question of Furstenberg for this class.
\end{abstract}
\maketitle

\section{Introduction}
The purpose of this paper is to study quasi-disjointness, finite products of PI systems and multiply minimal points.
We first recall the background related to those questions, then state our main results and outline their proofs.

Throughout this paper a {\it topological dynamical system} is a pair $(X,T)$, where $X$ is a nonempty compact metric space and $T$ is a homeomorphism of $X$. It is minimal if every orbit is dense. A point is minimal if its orbit closure is a minimal subsystem. A subset of a compact metric space is residual if it contains a dense $G_\delta$ set. We write $\Z$ for the integers and $\N$ for the positive integers.

\subsection{Background}
A {\it joining} of $(X,T)$ and $(Y,S)$ is a closed $(T\times S)$-invariant subset of $X\times Y$ that projects onto both coordinates. Furstenberg \cite{F67} defined two systems to be {\it disjoint} if their only joining is the full product $X\times Y$. He asked which systems are disjoint from every distal system and which are disjoint from every minimal system. Petersen \cite{P70} characterized the former as the minimal weakly mixing systems. For the latter question, see \cite{GT21,HSY20,HY05,O19,XY22} and the recent intrinsic characterizations by Huang, Shao, Xu and Ye \cite{HSXY}.

Berg introduced the notion of {\it quasi-disjointness} in ergodic theory and studied its behavior under products and inverse limits \cite{B71,B72}.
Moreira, Richter and Robertson \cite{MRR23} studied the notion for groups actions. So, it is natural to ask how to define the notion in topological dynamics.  Xu and Ye \cite{XY26} introduced two topological formulations for minimal systems. One uses the images of joinings in the maximal equicontinuous factors. The other uses minimality of fibers over the common equicontinuous factor. They proved permanence properties of quasi-disjointness and showed that each minimal PI system is quasi-disjoint from every minimal system. It remains there a question if the notions are the same. Our first result confirms that the two formulations agree.

The PI class arises in the structure theory of minimal systems. Furstenberg \cite{F63} showed that a minimal distal system can be obtained from a point by successive equicontinuous extensions and inverse limits. Allowing proximal extensions at successor stages gives a strictly PI (proximal-isometric) system. A minimal system $X$ is PI if there is a proximal factor map from a strictly PI system onto $X$. For a general minimal system $X$, the canonical structure theorem supplies a diagram
\[
 X\xleftarrow{\ \theta\ }X_\infty\xrightarrow{\ \pi_\infty\ }Y_\infty
\]
in which $\theta$ is proximal, $Y_\infty$ is strictly PI, and $\pi_\infty$ is relatively incontractible and weakly mixing of all orders. The canonical map $\pi_\infty$ is an isomorphism precisely when $X$ is PI. We give the definitions in Subsection~\ref{subsec:structure} and refer to \cite{EGS75,Mc76,V77}  for the structure theorem. Related applications of PI structure to enveloping semigroups, products of powers and characteristic factors can be found in \cite{G75,G94,CS22,WXY25}.

We use the PI structure to study the minimal subsystems of finite products and the occurrence of multiply minimal points. The latter problem has its origin in multiple recurrence. Write $x^{(k)}=(x,\ldots,x)\in X^k$ and $\tau_k=T\times T^2\times\cdots\times T^k$. The multiple Birkhoff recurrence theorem gives, for each $k$, a point $x$ for which $x^{(k)}$ is recurrent under $\tau_k$ \cite{F77,FW78}. Furstenberg \cite[p. 231]{F81} asked whether the diagonal point can be chosen to be uniformly recurrent, equivalently, minimal. A point $x$ is called \emph{multiply minimal} if $x^{(k)}$ is $\tau_k$-minimal for every $k\in\N$.

Huang, Shao and Ye \cite[Theorem A]{HSY22} constructed a minimal weakly mixing system in which every pair $(x,x)$ is transitive and nonminimal under $T\times T^2$. For PI systems the situation is different. An $M$-system is a transitive system with dense minimal points. Van der Woude \cite[Theorem 3.1]{V85} characterized the minimal PI systems as those for which every $M$-subsystem of $(X^2,T\times T)$ is minimal. Huang, Shao and Ye \cite[Theorem C]{HSY22} proved that for a minimal PI system every $M$-subsystem of $(X^k,\tau_k)$ is minimal. They asked whether a minimal PI system can have no multiply minimal point. Lin and Ouyang \cite{LO26} constructed a nontrivial open proximal extension of a minimal equicontinuous system in which every point is multiply minimal. Here we prove residuality of multiply minimal points for every minimal PI system.

\subsection{Main results}
Our first theorem concerns the relation between quasi-disjointness and strong quasi-disjointness. We recall the notation needed to state it.

Let $(X,T)$ and $(Y,S)$ be minimal systems. A factor map is a continuous surjection that intertwines the transformations. A system $(W,R)$ is equicontinuous if the family $\{R^n:n\in\Z\}$ is equicontinuous on $W$. Write $\pi_X:X\to X_{\mathrm{eq}}$ and $\pi_Y:Y\to Y_{\mathrm{eq}}$ for the maximal equicontinuous factor maps. Thus every equicontinuous factor of $X$ factors through $\pi_X$, and similarly for $Y$. A minimal equicontinuous system is a rotation on a compact metrizable abelian group. Let $\operatorname{Eq}(X,Y)$ be the maximal common equicontinuous factor of $X$ and $Y$. Write $\alpha$ and $\beta$ for the factor maps from $X$ and $Y$ onto this common factor, on which both transformations induce the same rotation. Consequently
\[
 \gamma:X\times Y\longrightarrow \operatorname{Eq}(X,Y),\qquad \gamma(x,y)=\alpha(x)-\beta(y),
\]
is invariant under $T\times S$. In particular, each fiber of $\gamma$ is a closed invariant set. The group model and the choice of origins are given in Subsection~\ref{subsec:phase}.

Following \cite{XY26}, the systems are \emph{quasi-disjoint} if the only joining $J$ with $(\pi_X\times\pi_Y)(J)=X_{\mathrm{eq}}\times Y_{\mathrm{eq}}$ is $X\times Y$. They are \emph{strongly quasi-disjoint} if $\gamma^{-1}(z)$ is minimal for a residual set of $z\in\operatorname{Eq}(X,Y)$.

\begin{theorem}\label{main1}
Let $(X,T)$ and $(Y,S)$ be minimal systems. The following are equivalent.
\begin{enumerate}[label=\textup{(\roman*)}]
\item The systems are quasi-disjoint.
\item The map $\gamma$ is $(T\times S)$-irreducible, that is, every closed $(T\times S)$-invariant subset of $X\times Y$ that maps onto $\operatorname{Eq}(X,Y)$ is the full product.
\item The systems are strongly quasi-disjoint.
\item Some fiber of $\gamma$ is a minimal subsystem of $(X\times Y,T\times S)$.
\end{enumerate}
\end{theorem}

Xu and Ye \cite[Theorem 3.9]{XY26} proved the equivalence of (iii) and (iv). The implication from (i) to (ii) connects the joining condition to the minimality of individual fibers.

\medskip

The second theorem deals with minimal subsystems of finite products of minimal PI systems. Xu and Ye \cite[Question 7.3]{XY26} asked whether a minimal product of two systems, each quasi-disjoint from a third minimal system, remains quasi-disjoint from that system. We answer this question when the first two systems are PI and also obtain a residual set of minimal points after adjoining an arbitrary minimal system.

For a system $(W,R)$, denote its set of minimal points by $\operatorname{Min}(W,R)$.
\begin{theorem}\label{main2}
Let $(X_i,T_i)$, $1\leq i\leq r$, be minimal PI systems, where $r\geq1$. Set $X=\prod_{i=1}^{r}X_i$ and $T=\prod_{i=1}^{r}T_i$.
\begin{enumerate}[label=\textup{(\roman*)}]
\item Every minimal subsystem of $(X,T)$ is PI. If each $(X_i,T_i)$ is strictly PI, then every minimal subsystem of $(X,T)$ is strictly PI.
\item For every minimal system $(Y,S)$, the set $\operatorname{Min}(X\times Y,T\times S)$ is residual in $X\times Y$.
\end{enumerate}
\end{theorem}

In particular, if $X_1\times X_2$ is minimal and both factors are PI, then $X_1\times X_2$ is PI and hence is quasi-disjoint from every minimal system.

\medskip

We next turn to multiple minimality. For a minimal system $(X,T)$, let $\Delta_k(X)=\{x^{(k)}:x\in X\}$ and let
\[
 N_k(X)=\overline{\bigcup_{n\in\Z}\tau_k^n\Delta_k(X)}\subset X^k.
\]
Our next result gives residuality of the $\tau_k$-minimal points in this orbit closure.

\begin{theorem}\label{main3}
Let $(X,T)$ be a minimal PI system. For every $k\in\N$, the $\tau_k$-minimal points form a residual subset of $N_k(X)$.
\end{theorem}

We pass from $N_k(X)$ to the diagonal to answer the questions of Huang, Shao and Ye \cite[Section 4.3, Questions 1 and 2]{HSY22}. They asked whether a minimal PI system can have no multiply minimal point, or even no point $x$ for which $(x,x)$ is piecewise syndetically recurrent under $T\times T^2$.

\begin{cor}\label{main4}
The multiply minimal points form a residual subset of every minimal PI system.
\end{cor}

For the second question, take $k=2$ and observe that a minimal point returns to each of its neighborhoods at a syndetic set of times, hence at a piecewise syndetic set of times.

\subsection{The main ideas of the proofs}
We begin with Theorem~\ref{main1}. The main point is to pass from a condition on joinings to a statement about individual fibers of $\gamma$.
The minimal subsets of $X_{\mathrm{eq}}\times Y_{\mathrm{eq}}$ are the cosets of the closed subgroup generated by the product rotation. If a closed invariant subset of $X\times Y$ maps onto $\operatorname{Eq}(X,Y)$, its equicontinuous image meets every coset and hence contains every coset. Quasi-disjointness then gives irreducibility of $\gamma$. Lemma~\ref{irreducible} gives a residual set of minimal fibers. Conversely, the translates of one minimal fiber by $T^m\times S^n$, $m,n\in\Z$, are again minimal fibers, and their union is dense. A joining with full equicontinuous image contains all these translates.

For Theorem~\ref{main2}(i), we first consider two strictly PI systems and project a minimal subsystem of their product along a strict PI tower of one factor. The restricted bonding maps remain proximal or equicontinuous, and compactness gives the inverse limit at each limit stage. Induction gives the assertion for finitely many strictly PI systems. For general PI systems, we lift the factors to strictly PI systems and use the fact that a finite product of proximal extensions is proximal.

For Theorem~\ref{main2}(ii), we first fix a point $x$ in a minimal PI system. The map $y\mapsto\gamma(x,y)$ is semiopen, so the inverse image of the residual set of minimal fibers is residual in $Y$. Thus $(x,y)$ is minimal for a residual set of $y$. We apply the Kuratowski--Ulam theorem to pass from the fibers to the whole product, and then proceed by induction on the number of factors.

In Theorem~\ref{main3}, the space $N_k(X)$ carries two commuting transformations, the diagonal transformation and $\tau_k$. To follow minimality for the second transformation through the PI tower, we use the orbit decomposition of Akin and Glasner \cite{AG98}. We show that residuality of minimal points for the second transformation is preserved under factors, proximal and equicontinuous extensions, and countable inverse limits. The coordinatewise maps on $N_k(X)$ preserve the corresponding extension and inverse limit structures.

It remains to pass from $N_k(X)$ back to the diagonal. We use the two coordinate maps from $N_{k+1}(X)$ to $X$ and $N_k(X)$. For a residual set of $x$, the fiber of the first map is $\{x\}$ times the $\tau_k$-orbit closure of $x^{(k)}$. This orbit closure contains a point that is both transitive and minimal, and hence is itself minimal. Intersecting the resulting residual sets over $k\in\N$ gives Corollary~\ref{main4}.

\subsection{The organization of the paper}
In Section~\ref{sec2} we give the preliminaries. In Section~\ref{sec3} we prove Theorems~\ref{main1} and~\ref{main2}, on quasi-disjointness and finite products of minimal PI systems. Section~\ref{sec4} is devoted to the proof of Theorem~\ref{main3} and its application to Corollary~\ref{main4}. 

\section{Preliminaries}\label{sec2}
In this section we provide necessary preliminaries.

\subsection{Extensions and the structure of minimal systems}\label{subsec:structure}

Let $(X,T)$ be a system with compatible metric $d_X$. We write
$\operatorname{Orb}_T(x)=\{T^nx:n\in\Z\}$. A subset $A\subset X$ is invariant if $TA=A$. By a subsystem we mean a nonempty closed invariant subset with the restricted transformation. The system is transitive if for all nonempty open sets $U,V\subset X$ there is $n\in\Z$ with $T^nU\cap V\ne\emptyset$.
A pair $(x,x')$ is proximal if $\inf_{n\in\Z}d_X(T^nx,T^nx')=0$.

For general background on minimal systems and their extensions we refer to \cite{A88}.
Let $\pi:(X,T)\to(Y,S)$ be a factor map. For $m\geq2$, put
\[
 R_\pi^{(m)}=\{(x_1,\ldots,x_m)\in X^m:\pi(x_1)=\cdots=\pi(x_m)\},
 \qquad R_\pi=R_\pi^{(2)}.
\]
The extension is \emph{proximal} if every pair in $R_\pi$ is proximal, and \emph{distal} if the only proximal pairs in $R_\pi$ are on the diagonal.
It is \emph{equicontinuous} if for every $\varepsilon>0$ there exists $\delta>0$ such that, whenever $(x,x')\in R_\pi$ and $d_X(x,x')<\delta$, one has $d_X(T^nx,T^nx')<\varepsilon$ for every $n\in\Z$.
A system is distal or equicontinuous if its map to a point has the corresponding property.
The map $\pi$ is \emph{almost one-to-one} if the set of $x\in X$ such that $\pi^{-1}(\pi(x))=\{x\}$ is a dense $G_\delta$ subset of $X$.

For extensions of minimal systems, $\pi$ is \emph{relatively incontractible} (RIC) if it is open and the minimal points of $T^{\times m}$ are dense in $R_\pi^{(m)}$ for every $m\geq2$, where $T^{\times m}=T\times\cdots\times T$ ($m$ factors). It is \emph{weakly mixing} if $(R_\pi,T\times T)$ is transitive, and \emph{weakly mixing of all orders} if $(R_\pi^{(m)},T^{\times m})$ is transitive for every $m\geq2$.

Let $\pi:(X,T)\to(Y,S)$ be an extension of minimal systems. A tower for $\pi$ consists of a countable ordinal $\eta$, minimal systems $(X_\alpha,T_\alpha)$ for $0\leq\alpha\leq\eta$, and factor maps
\[
 \pi_{\alpha,\beta}:(X_\alpha,T_\alpha)\longrightarrow(X_\beta,T_\beta)
 \qquad(0\leq\beta\leq\alpha\leq\eta)
\]
with the following properties.
\begin{enumerate}[label=\textup{(\roman*)}]
\item $(X_0,T_0)=(Y,S)$, $(X_\eta,T_\eta)=(X,T)$ and $\pi=\pi_{\eta,0}$.
\item $\pi_{\alpha,\alpha}=\id_{X_\alpha}$ and
$\pi_{\alpha,\gamma}=\pi_{\beta,\gamma}\circ\pi_{\alpha,\beta}$ for $\gamma\leq\beta\leq\alpha$.
\item For each nonzero limit ordinal $\lambda\leq\eta$, the coordinate maps identify $(X_\lambda,T_\lambda)$ with
$\varprojlim_{\alpha<\lambda}(X_\alpha,T_\alpha)$.
\end{enumerate}
The extension $\pi$ is \emph{strictly PI} if it admits such a tower in which each successor map $\pi_{\alpha+1,\alpha}$ is proximal or equicontinuous. A minimal system $X$ is \emph{strictly PI} if its map onto a point is strictly PI. It is \emph{PI} if there is a strictly PI system $\widetilde X$ and a proximal factor map $\widetilde X\to X$.

For completeness we state the form of the canonical structure theorem used in the introduction \cite{EGS75,Mc76,V77}. For each minimal system $(X,T)$ there are minimal systems $X_\infty,Y_\infty$ and factor maps $\theta:X_\infty\to X$, $\pi_\infty:X_\infty\to Y_\infty$. Here $\theta$ is proximal, $Y_\infty$ is strictly PI, and $\pi_\infty$ is RIC and weakly mixing of all orders. For the canonical construction, $\pi_\infty$ is an isomorphism if and only if $X$ is PI. The tower used to prove Theorems~\ref{main2} and~\ref{main3} may be any strict PI tower for the chosen strictly PI cover.

\subsection{Semiopen maps and residual sets}

A continuous surjection $\pi:X\to Y$ is \emph{semiopen} if $\pi(U)$ has nonempty interior for every nonempty open set $U\subset X$.

We shall use the following properties of semiopen maps.

\begin{lemma}[{\cite[Chapter 1, Theorem 15]{A88}}]\label{semiopen of factor}
Let $\pi:(X,T)\to(Y,S)$ be a factor map between minimal systems. Then $\pi$ is semiopen.
\end{lemma}

The same conclusion holds for minimal actions of an arbitrary topological group
\cite[Remark 2.4(b)]{V85}. In particular, we will use it for minimal $\Z^2$-actions.

 \begin{lemma}\label{semiopen-1}\cite[Lemma 2.3]{XY26}
Let $\pi:X\to Y$ be a continuous semiopen surjection between compact metric spaces.
If $B$ is residual in $Y$, then $\pi^{-1}(B)$ is residual in $X$.
\end{lemma}

Veech \cite[Proposition 3.1]{V70} proved the following result for factor maps between minimal systems.

\begin{lemma}\label{semiopen-2}
Let $\pi:X\to Y$ be a continuous semiopen surjection between compact metric spaces.
If $A$ is residual in $X$, then for a residual set of $y\in Y$ the section $A\cap\pi^{-1}(y)$ is residual in $\pi^{-1}(y)$.
In particular, $\pi(A)$ is residual in $Y$.
\end{lemma}

A subset of a topological space has the \emph{Baire property} if it differs from an open set by a meager set. Every Borel set has the Baire property.
The following gives the form of the Kuratowski--Ulam theorem \cite{KU32} needed below.

\begin{lemma}\label{fiberwise}
Let $\pi:X\to Y$ be a continuous semiopen surjection between compact metric spaces, and let $A\subset X$ have the Baire property.
Then $A$ is residual in $X$ if and only if $A\cap\pi^{-1}(y)$ is residual in $\pi^{-1}(y)$ for a residual set of $y\in Y$.
\end{lemma}

\begin{proof}
The forward implication follows from Lemma~\ref{semiopen-2}.
For the converse, suppose the fiberwise conclusion holds and $A$ is not residual.
By the Baire property, there is a nonempty open set $U\subset X$ such that $A\cap U$ is meager in $U$, and hence in $X$.
Apply Lemma~\ref{semiopen-2} to the residual set $D=X\setminus(A\cap U)$.
Since $\pi(U)$ has nonempty interior, we may choose $y\in\pi(U)$ such that both $D$ and $A$ have residual sections in $\pi^{-1}(y)$.
Their sections therefore meet in the nonempty relatively open set $U\cap\pi^{-1}(y)$, contradicting the definition of $D$.
\end{proof}

For a factor map $\pi:(X,T)\to(Y,\id)$, each fiber is $T$-invariant.
Recall that $\pi$ is \emph{$T$-irreducible} if every closed $T$-invariant set mapping onto $Y$ equals $X$.

Xu and Ye \cite[Lemma 3.6]{XY26} proved that for every factor map $\pi:(X,T)\to(Y,\id)$, the set
of $y\in Y$ for which $\pi^{-1}(y)$ is minimal is a $G_\delta$ subset of $Y$.
We show that if $\pi$ is also $T$-irreducible, then this set is dense in $Y$.

\begin{lemma}\label{irreducible}
Let $\pi:(X,T)\to(Y,\id)$ be a $T$-irreducible factor map. Then
\[
Y_{\min}=\{y\in Y:\pi^{-1}(y)\text{ is }T\text{-minimal}\}
\]
is a dense $G_\delta$ subset of $Y$.
\end{lemma}

\begin{proof}
Choose a countable family of pairs $(C,D)$ of disjoint closed sets such that for every compact set $M\subset X$ and $x\in X\setminus M$, some pair satisfies $x\in C$ and $M\subset D$.
For example, take disjoint finite unions of closures of balls from a countable base.
For each such pair put
\[
K_D=\bigcap_{n\in\Z}T^{-n}D,\qquad E_{C,D}=\pi(C)\cap\pi(K_D).
\]
The set $E_{C,D}$ is closed. If it contained a nonempty open set $V$, the closed $T$-invariant set
\[
\pi^{-1}(Y\setminus V)\cup K_D
\]
would map onto $Y$ and would miss every point of $C\cap\pi^{-1}(V)$.
This set of missed points is nonempty since $V\subset\pi(C)$, contradicting irreducibility.
Thus each $E_{C,D}$ is nowhere dense.

If $\pi^{-1}(y)$ is not minimal, let $M$ be a proper minimal subset of this fiber and choose $x\in\pi^{-1}(y)\setminus M$.
For a pair separating $x$ and $M$ as above, invariance gives $M\subset K_D$, so $y\in E_{C,D}$.
Conversely, for $y\in E_{C,D}$, the nonempty closed invariant subset $K_D\cap\pi^{-1}(y)$ misses a point of $C\cap\pi^{-1}(y)$.
Hence $Y\setminus Y_{\min}$ is the countable union of the sets $E_{C,D}$.
\end{proof}

\subsection{The common equicontinuous factor and quasi-disjointness}\label{subsec:phase}

We recall the construction of the maximal common equicontinuous factor and the two notions of quasi-disjointness studied by Xu and Ye \cite{XY26}.
Let $(X,T)$ and $(Y,S)$ be minimal systems. Choose origins in their maximal equicontinuous factors and identify these factors with the group rotations $(X_{\mathrm{eq}},R_a)$ and $(Y_{\mathrm{eq}},R_b)$, where $R_a(u)=u+a$ and $R_b(v)=v+b$. Denote the corresponding factor maps by $\pi_X$ and $\pi_Y$. Put
\[
 K=X_{\mathrm{eq}}\times Y_{\mathrm{eq}},\qquad
 H=\overline{\{(na,nb):n\in\Z\}},\qquad
 \operatorname{Eq}(X,Y)=K/H.
\]
Let $q:K\to\operatorname{Eq}(X,Y)$ be the quotient homomorphism and set $c=q(a,0)=q(0,-b)$. Define
\[
 \alpha(x)=q(\pi_X(x),0),\qquad
 \beta(y)=q(0,-\pi_Y(y)).
\]
Both maps intertwine the dynamics with the rotation $R_c$. Since $a$ and $b$ generate dense cyclic subgroups, both coordinate projections of $H$ are onto. Thus every coset has a representative in $X_{\mathrm{eq}}\times\{0\}$ and one in $\{0\}\times Y_{\mathrm{eq}}$. It follows that $\alpha$ and $\beta$ are onto and $(\operatorname{Eq}(X,Y),R_c)$ is a common minimal equicontinuous factor.

To see maximality, let $(L,R_d)$ be another common equicontinuous factor. Its factor maps descend to the two maximal equicontinuous factors. After translating their values at the origins to zero, the resulting maps are continuous homomorphisms $f:X_{\mathrm{eq}}\to L$ and $g:Y_{\mathrm{eq}}\to L$ with $f(a)=g(b)=d$. Indeed, equivariance determines each normalized map on the dense cyclic subgroup. The homomorphism $(u,v)\mapsto f(u)-g(v)$ vanishes on $H$ and hence descends to a factor map $(\operatorname{Eq}(X,Y),R_c)\to(L,R_d)$. For more details on the maximal common equicontinuous factor, see \cite[Section 3.1]{XY26}.

The map
\[
 \gamma=q\circ(\pi_X\times\pi_Y):X\times Y\longrightarrow\operatorname{Eq}(X,Y)
\]
satisfies $\gamma(x,y)=\alpha(x)-\beta(y)$ and $\gamma(Tx,Sy)=\gamma(x,y)$. Hence $\gamma$ is a factor map when the common factor is equipped with the identity map, and each fiber of $\gamma$ is invariant under $T\times S$. The maps $\pi_X$ and $\pi_Y$ are semiopen. As open rectangles form a base, their product $\pi_X\times\pi_Y$ is semiopen as well. Since $q$ is open, $\gamma$ is semiopen.

Recall that a \emph{joining} of $(X,T)$ and $(Y,S)$ is a closed $(T\times S)$-invariant subset of $X\times Y$ that projects onto both coordinates. We say that $X$ and $Y$ are \emph{quasi-disjoint}, denoted by $X\perp_Q Y$, if $X\times Y$ is the only joining $J$ for which
\[
 (\pi_X\times\pi_Y)(J)=X_{\mathrm{eq}}\times Y_{\mathrm{eq}}.
\]
We say that $X$ and $Y$ are \emph{strongly quasi-disjoint}, denoted by $X\perp_{SQ}Y$, if there is a residual set $\Omega\subset\operatorname{Eq}(X,Y)$ such that $\gamma^{-1}(z)$ is a minimal subset of $(X\times Y,T\times S)$ for every $z\in\Omega$.

Xu and Ye showed that $X\perp_Q Y$ if and only if some fiber of $\gamma$ contains a unique minimal subset, and that $X\perp_{SQ}Y$ if and only if some fiber is itself minimal \cite[Theorems 1.1 and 3.9]{XY26}. In particular, strong quasi-disjointness implies quasi-disjointness. Theorem~\ref{main1} gives the converse.

\subsection{Multiply minimal points and the systems \texorpdfstring{$N_k(X)$}{Nk(X)}}

Let $(X,T)$ be a system and let $k\in\N$. Write $x^{(k)}=(x,\ldots,x)\in X^k$ and $\Delta_k(X)=\{x^{(k)}:x\in X\}$. On $X^k$ consider the commuting homeomorphisms
\[
\begin{aligned}
 \sigma_k&=\underbrace{T\times\cdots\times T}_{k\text{ times}},\\
 \tau_k&=T\times T^2\times\cdots\times T^k,\\
 \rho_k&=\id\times T\times\cdots\times T^{k-1}.
\end{aligned}
\]
Here $\sigma_1=\tau_1=T$ and $\rho_1=\id$. Since $\tau_k=\rho_k\sigma_k$ and $\sigma_k\Delta_k(X)=\Delta_k(X)$, we may write
\[
 N_k(X)=\overline{\bigcup_{n\in\Z}\tau_k^n\Delta_k(X)}
       =\overline{\bigcup_{n\in\Z}\rho_k^n\Delta_k(X)}.
\]
A point $x\in X$ is called \emph{multiply minimal} if $x^{(k)}$ is $\tau_k$-minimal for every $k\in\N$. For a fixed $k$, we use the notation
\[
 \operatorname{Min}_k(X)=\{x\in X:x^{(k)}\text{ is }\tau_k\text{-minimal}\}.
\]
For $x\in X$, write
\[
 N_k[x]=\{(x_1,\ldots,x_k)\in N_k(X):x_1=x\}.
\]
When the underlying transformation is $S$, the same notation refers to the corresponding products formed from $S$.

Two commuting homeomorphisms $T,S$ of a compact metric space $X$ define a \emph{jointly minimal} system $(X,T,S)$ if there is no proper nonempty closed subset of $X$ invariant under both $T$ and $S$. The following theorem of Glasner \cite{G94} will be used in Section~\ref{sec4}. For a short proof using the enveloping semigroup, see \cite[Proposition 1.55]{G03}.

\begin{theorem}\label{N_k-minmal}
If $(X,T)$ is minimal and $k\in\N$, then $(N_k(X),\sigma_k,\tau_k)$ is jointly minimal and its $\tau_k$-minimal points are dense in $N_k(X)$.
\end{theorem}

\subsection{Hyperspaces}

For a compact metric space $(X,d_X)$, let $2^X$ denote the space of all nonempty closed subsets of $X$. With $d_X(x,A)=\inf_{a\in A}d_X(x,a)$, the Hausdorff metric is given by
\[
d_H(A,B)=\max\left\{\sup_{a\in A}d_X(a,B),\ \sup_{b\in B}d_X(b,A)\right\},
\qquad A,B\in 2^X.
\]
The space $(2^X,d_H)$ is compact. A homeomorphism $T$ of $X$ induces a homeomorphism of $2^X$ given by $A\mapsto TA$.

Let $F:Y\to 2^X$. We say that $F$ is \emph{lower semicontinuous} if $\{y:F(y)\cap U\ne\emptyset\}$ is open in $Y$ for every open set $U\subset X$, and \emph{upper semicontinuous} if $\{y:F(y)\subset U\}$ is open for every such $U$.

As an example which we shall use in Section~\ref{sec4}, consider the orbit closure map
\[
 \Phi:X\to 2^X,\qquad \Phi(x)=\overline{\{T^nx:n\in\Z\}}.
\]
It is lower semicontinuous (see \cite[Section 4]{G94}).

For the following continuity theorem see \cite[Theorem 2]{Fort51} or \cite[p. 394]{K66} and \cite[pp. 70--71]{K68}.

\begin{theorem}\label{semi-cout}
Let $X$ and $Y$ be compact metric spaces. If $F:Y\to 2^X$ is lower semicontinuous or upper semicontinuous, its points of continuity in the Hausdorff metric form a dense $G_\delta$ subset of $Y$.
\end{theorem}

\section{Quasi-disjointness and finite products of PI systems}\label{sec3}

In this section, we prove Theorem~\ref{main1} and derive the product results stated in Theorem~\ref{main2}.

\subsection{Proof of Theorem~\ref{main1}}

Let $(X,T)$ and $(Y,S)$ be minimal systems. Write their maximal equicontinuous factors as the group rotations $(X_{\mathrm{eq}},R_a)$ and $(Y_{\mathrm{eq}},R_b)$, with factor maps $\pi_X$ and $\pi_Y$, respectively. Recall from Subsection~\ref{subsec:phase} that
\[
  H=\overline{\{(na,nb):n\in\Z\}},\qquad
  \operatorname{Eq}(X,Y)=(X_{\mathrm{eq}}\times Y_{\mathrm{eq}})/H.
\]
If $q$ denotes the quotient map, then $c=q(a,0)=q(0,-b)$ and the phase map is $\gamma=q\circ(\pi_X\times\pi_Y)$. The cosets of $H$ are precisely the orbit closures of the rotation $R_a\times R_b$, so each coset is minimal.

\begin{proof}[Proof of Theorem~\ref{main1}]
\emph{(i) $\Rightarrow$ (ii).}
Suppose that $(X,T)$ and $(Y,S)$ are quasi-disjoint, and let $A\subset X\times Y$ be closed and $(T\times S)$-invariant with $\gamma(A)=\operatorname{Eq}(X,Y)$. The coordinate projections of $A$ are nonempty closed invariant subsets of $X$ and $Y$, respectively. By minimality, $A$ is a joining.

The set $(\pi_X\times\pi_Y)(A)$ is closed and invariant under $R_a\times R_b$. Since $\gamma(A)=\operatorname{Eq}(X,Y)$, it meets every coset of $H$. By minimality of each coset,
\[
  (\pi_X\times\pi_Y)(A)=X_{\mathrm{eq}}\times Y_{\mathrm{eq}}.
\]
Quasi-disjointness now gives $A=X\times Y$. Thus $\gamma$ is $(T\times S)$-irreducible.

\emph{(ii) $\Rightarrow$ (iii).}
Apply Lemma~\ref{irreducible} to $\gamma:(X\times Y,T\times S)\to(\operatorname{Eq}(X,Y),\id)$. It gives a dense $G_\delta$ subset of $\operatorname{Eq}(X,Y)$ over which every fiber is minimal.

\emph{(iii) $\Rightarrow$ (iv).}
A residual subset of the nonempty compact metric space $\operatorname{Eq}(X,Y)$ is nonempty.

\emph{(iv) $\Rightarrow$ (i).}
Choose $z\in\operatorname{Eq}(X,Y)$ such that $\gamma^{-1}(z)$ is minimal, and fix $(x,y)\in\gamma^{-1}(z)$. For $m,n\in\Z$ one has
\[
  (T^m\times S^n)\gamma^{-1}(z)=\gamma^{-1}(z+(m-n)c).
\]
Indeed, $\gamma(T^mu,S^nv)=\gamma(u,v)+(m-n)c$ for every $(u,v)\in X\times Y$. Since $T^m\times S^n$ commutes with $T\times S$, each of these fibers is also minimal.

Let $J$ be a joining of $(X,T)$ and $(Y,S)$ with $(\pi_X\times\pi_Y)(J)=X_{\mathrm{eq}}\times Y_{\mathrm{eq}}$. Then $\gamma(J)=\operatorname{Eq}(X,Y)$, so $J$ meets each of the above minimal fibers. Its intersection with any such fiber is closed and invariant, and hence $J$ contains the entire fiber. In particular, $(T^mx,S^ny)\in J$ for all $m,n\in\Z$. Since $\operatorname{Orb}_T(x)\times\operatorname{Orb}_S(y)$ is dense in $X\times Y$, we have $J=X\times Y$.
\end{proof}

Xu and Ye \cite{XY26} established several permanence properties for quasi-disjointness. Since Theorem~\ref{main1} shows that strong quasi-disjointness coincides with quasi-disjointness, strong quasi-disjointness inherits these properties. We state this as the following corollary.

\begin{cor}\label{cor:quasi-dis}
For minimal systems, the following assertions hold.
\begin{enumerate}[label=\textup{(\roman*)}]
\item Strong quasi-disjointness is preserved under taking factors, proximal extensions, equicontinuous extensions and countable inverse limits.
\item Every minimal PI system is strongly quasi-disjoint from every minimal system.
\end{enumerate}
\end{cor}

\begin{proof}
By Theorem~\ref{main1}, it suffices to apply the corresponding results for quasi-disjointness. Assertion~(i) follows from \cite[Theorem 4.4, Lemma 4.2, Theorem 5.6 and Lemma 6.1]{XY26}, and assertion~(ii) follows from \cite[Theorem 6.2]{XY26}.
\end{proof}

\subsection{Minimal subsystems of products of PI systems}

Recall that a minimal PI system is a proximal factor of a strictly PI system. To pass from strictly PI systems to PI systems in a finite product, we use the following fact about proximal extensions.

\begin{lemma}\label{lem:prod-proximal}
For $1\leq i\leq r$, let $\pi_i:(\widetilde X_i,\widetilde T_i)\to(X_i,T_i)$ be a proximal extension. Then $\pi_1\times\cdots\times\pi_r$ is proximal for the product transformations. Its restriction to any closed invariant subsystem of $\prod_{i=1}^r\widetilde X_i$ is a proximal extension of its image.
\end{lemma}

\begin{proof}
Write $R=\widetilde T_1\times\cdots\times\widetilde T_r$ and let $u,v\in\prod_{i=1}^r\widetilde X_i$ have the same image under $\pi_1\times\cdots\times\pi_r$. Let $L$ be a minimal subset of $\overline{\operatorname{Orb}_{R\times R}(u,v)}$.
Projection onto the $i$th pair of coordinates maps $L$ onto a minimal set $L_i$ contained in the fiber relation of $\pi_i$. Every pair in $L_i$ is proximal, so its orbit closure meets the diagonal of $\widetilde X_i^2$. This diagonal is closed and invariant. Hence $L_i$ is contained in it. It follows for all $i$ that $L$ is contained in the diagonal of $(\prod_{i=1}^r\widetilde X_i)^2$. Thus $(u,v)$ is proximal. The same conclusion holds for pairs in any closed invariant subsystem.
\end{proof}

\begin{proof}[Proof of Theorem~\ref{main2}(i)]
We first consider strictly PI systems and then use Lemma~\ref{lem:prod-proximal} to pass to PI systems.

\textbf{Step 1. The case of two strictly PI systems.}
Let $(X,T)$ and $(Y,S)$ be strictly PI, and let
$M\subset X\times Y$ be a minimal subsystem. Choose a strict PI tower
$(X_\alpha)_{\alpha\leq\eta}$ for $X$, with $X_0$ a singleton,
$X_\eta=X$ and bonding maps $\pi_{\alpha,\beta}:X_\alpha\to X_\beta$ for $\beta\leq\alpha$.
Put
\[
  M_\alpha=(\pi_{\eta,\alpha}\times\id_Y)(M)\subset X_\alpha\times Y
  \qquad(\alpha\leq\eta).
\]
Every $M_\alpha$ is minimal. We identify $M_0$ with $Y$, since $M$
projects onto $Y$, and $M_\eta$ with $M$. At a successor stage the map
$M_{\alpha+1}\to M_\alpha$ is the restriction of
$\pi_{\alpha+1,\alpha}\times\id_Y$. Points in one fiber have the same
$Y$-coordinate. The restricted map is consequently proximal or
equicontinuous according as $\pi_{\alpha+1,\alpha}$ is proximal or
equicontinuous.

At a limit ordinal $\lambda\leq\eta$, the natural map
$M_\lambda\to\varprojlim_{\alpha<\lambda}M_\alpha$ is injective because
$X_\lambda=\varprojlim_{\alpha<\lambda}X_\alpha$.
For any compatible family $(m_\alpha)_{\alpha<\lambda}$, the sets
\[
  \{m\in M:(\pi_{\eta,\alpha}\times\id_Y)(m)=m_\alpha\},
  \qquad \alpha<\lambda,
\]
are nonempty, compact and nested. A point of their intersection supplies
the required preimage in $M_\lambda$. This proves surjectivity.
Appending the tower $(M_\alpha)_{\alpha\leq\eta}$ to a strict PI tower
for $Y$ shows that $M$ is strictly PI.

\textbf{Step 2. The case of finitely many strictly PI systems.}
We use induction on the number of factors. The projection of a minimal subsystem $M$ of
$X_1\times\cdots\times X_r$ onto the first $r-1$ coordinates is a minimal
subsystem $M'$. By induction, $M'$ is strictly PI. Applying Step~1 to
$M\subset M'\times X_r$ proves that $M$ is strictly PI.

\textbf{Step 3. The case of finitely many PI systems.}
Suppose that each $X_i$ is PI. Choose proximal extensions
$\pi_i:\widetilde X_i\to X_i$ with $\widetilde X_i$ strictly PI.
If $M\subset X_1\times\cdots\times X_r$ is minimal, choose a minimal
subset $\widetilde M$ of $(\pi_1\times\cdots\times\pi_r)^{-1}(M)$.
It projects onto $M$ by minimality. By Step~2,
$\widetilde M$ is strictly PI, and Lemma~\ref{lem:prod-proximal} shows
that $\widetilde M\to M$ is proximal. Thus $M$ is PI.
\end{proof}

\subsection{Residual minimal points in finite products}

We turn to Theorem~\ref{main2}(ii). We first prove a pointwise statement which will serve as the starting point of the induction on the number of factors.

\begin{lemma}\label{lem:pointwise-residual}
Let $(X,T)$ be a minimal PI system and let $(Y,S)$ be minimal.
For every $x\in X$, the set
\[
  \{y\in Y:(x,y)\in\operatorname{Min}(X\times Y,T\times S)\}
\]
is residual in $Y$.
\end{lemma}

\begin{proof}
By Corollary~\ref{cor:quasi-dis}(ii), there is a residual set $\Omega\subset\operatorname{Eq}(X,Y)$
such that $\gamma^{-1}(z)$ is minimal for every $z\in\Omega$.
Fix $x\in X$. Since $\gamma(x,y)=\alpha(x)-\beta(y)$, the map
$\gamma_x:y\mapsto\gamma(x,y)$ is the composition of the factor map
$\beta:(Y,S)\to(\operatorname{Eq}(X,Y),R_c)$ with the homeomorphism
$z\mapsto\alpha(x)-z$ of $\operatorname{Eq}(X,Y)$. In particular, $\gamma_x$ maps onto $\operatorname{Eq}(X,Y)$
and is semiopen by Lemma~\ref{semiopen of factor}.
Hence $\gamma_x^{-1}(\Omega)$ is residual by Lemma~\ref{semiopen-1}.
Every $y$ in this set gives a point $(x,y)$ belonging to a minimal
fiber of $\gamma$.
\end{proof}

We now prove Theorem~\ref{main2}(ii). At each step of the induction, we use the Kuratowski--Ulam theorem to pass from residuality in the fibers to residuality in the whole product.

\begin{proof}[Proof of Theorem~\ref{main2}(ii)]
For a compact metric system $(W,F)$, the set $\operatorname{Min}(W,F)$
is Borel. Indeed, a point is minimal precisely when its return times
to each neighborhood have bounded gaps. For any compatible metric $d$,
this gives
\[
  \operatorname{Min}(W,F)
  =\bigcap_{m\geq1}\bigcup_{L\geq1}\bigcap_{n\in\Z}
     \bigcup_{j=0}^{L}\{w\in W:d(F^{n+j}w,w)<1/m\}.
\]

Suppose $(Z,R)$ has a residual set of minimal points and every minimal
subsystem of $Z$ is PI. We show that
$\mathcal M=\operatorname{Min}(Z\times Y,R\times S)$ is residual for
every minimal system $(Y,S)$. For each $z\in\operatorname{Min}(Z,R)$,
the orbit closure $Z_z=\overline{\operatorname{Orb}_R(z)}$ is a minimal
PI system. By Lemma~\ref{lem:pointwise-residual} applied to $Z_z$ and
$Y$, the section $\{y\in Y:(z,y)\in\mathcal M\}$ is residual in $Y$.
Since $\mathcal M$ is Borel and these sections are residual for a residual
set of $z$, the Kuratowski--Ulam theorem (Lemma~\ref{fiberwise}) gives
the assertion.

Now put $Z_j=X_1\times\cdots\times X_j$, with the product
transformation. Every point of $Z_1$ is minimal. By part~(i), each
minimal subsystem of $Z_j$ is PI. Applying the preceding argument with
$Z=Z_j$ and $Y=X_{j+1}$ successively for $1\leq j<r$ shows that the
minimal points are residual in $Z_r$. A final application with $Z=Z_r$
and the given system $(Y,S)$ proves part~(ii).
\end{proof}

\section{Multiply minimal points in PI systems}\label{sec4}

In this section we prove Theorem~\ref{main3} and Corollary~\ref{main4}.

\subsection{Minimal points for one of two commuting transformations}

We first prove two lemmas that will be used to establish the permanence properties needed for the PI tower.

\begin{lemma}\label{min-dense}
Let $(X,T,S)$ be jointly minimal. Then $\operatorname{Min}(X,S)$ is dense in $X$.
Moreover, if $v$ is $S$-minimal and $(u,v)$ is proximal under $S$, then
$v\in\overline{\operatorname{Orb}_S(u)}$.
\end{lemma}

\begin{proof}
Take an $S$-minimal point $v$. Since $T$ and $S$ commute, every
$T^nS^mv$, $m,n\in\Z$, is $S$-minimal. These points are dense by
joint minimality. For the second assertion, proximality gives a point in the
intersection of the $S$-orbit closures of $u$ and $v$. This intersection is
closed and $S$-invariant, so it contains the minimal orbit closure of $v$.
\end{proof}

Recall that $2^X$ denotes the hyperspace of nonempty closed subsets of $X$, equipped with the Hausdorff metric. The following construction uses the topological orbit decomposition of Akin and Glasner~\cite{AG98}.

\begin{lemma}\label{lem:lift}
Suppose that $(X,T,S)$ is jointly minimal and $\operatorname{Min}(X,S)$ is
residual in $X$. There exist a jointly minimal system $(X^*,T^*,S^*)$,
a minimal system $(Y,R)$ and factor maps
\[
 (X,T,S)\ \xleftarrow{\ \pi\ }\ (X^*,T^*,S^*)\
            \xrightarrow{\ \Psi\ }\ (Y,R,\id)
\]
such that $\pi$ is almost one-to-one and $\Psi$ is open and $S^*$-irreducible.
\end{lemma}

\begin{proof}
Let $\Phi(x)=\overline{\operatorname{Orb}_S(x)}\in 2^X$ and let $X_c$ be the
set of continuity points of $\Phi$. The map $\Phi$ is lower semicontinuous,
so $X_c$ is a dense $G_\delta$ set by Theorem~\ref{semi-cout}. The identities
$\Phi(Tx)=T\Phi(x)$ and $\Phi(Sx)=\Phi(x)$ show that $X_c$ is invariant
under $T$ and $S$. Put
\[
 X^*=\overline{\{(x,\Phi(x)):x\in X_c\}},\qquad
 Y=\overline{\{\Phi(x):x\in X_c\}},
\]
where the closures are taken in $X\times 2^X$ and $2^X$, respectively.
We claim that
\[
 X^*=\{(x,K)\in X\times Y:x\in K\}.
\]
One inclusion follows from closedness of the relation $x\in K$.
For the other, take $K\in Y$ and $x\in K$. Choose $x_i\in X_c$ such that
$\Phi(x_i)\to K$ in the Hausdorff metric. There are $n_i\in\Z$ with
$S^{n_i}x_i\to x$. Since $S^{n_i}x_i\in X_c$ and
$\Phi(S^{n_i}x_i)=\Phi(x_i)$, we have $(x,K)\in X^*$.

Let $\pi$ and $\Psi$ be the two coordinate projections and set
\[
 T^*(x,K)=(Tx,TK),\qquad S^*(x,K)=(Sx,K),\qquad R(K)=TK.
\]
The maps $\pi$ and $\Psi$ are onto. For $x\in X_c$, continuity at $x$
gives $\pi^{-1}(x)=\{(x,\Phi(x))\}$. These points form a dense $G_\delta$
set in $X^*$, namely $\pi^{-1}(X_c)$. Thus $\pi$ is almost one-to-one.
Every nonempty closed jointly invariant subset of $X^*$ maps onto $X$
and hence contains these singleton fibers. This proves joint minimality of
$X^*$, and minimality of $(Y,R)$ follows by projection.
For open $U\subset X$ and $V\subset 2^X$, the incidence description gives
\[
 \Psi\bigl(X^*\cap(U\times V)\bigr)
   =Y\cap V\cap\{K\in 2^X:K\cap U\ne\emptyset\}.
\]
The right-hand side is open in $Y$, so $\Psi$ is open.

Finally, take a dense $G_\delta$ set $D\subset X_c\cap\operatorname{Min}(X,S)$.
The set $\{(x,\Phi(x)):x\in D\}$ is dense in $X^*$ by continuity of $\Phi$
at every point of $X_c$. For $x\in D$, the fiber over $\Phi(x)$ is
$\Phi(x)\times\{\Phi(x)\}$, which is $S^*$-minimal. Any closed
$S^*$-invariant subset mapping onto $Y$ contains each of these fibers,
and hence equals $X^*$.
\end{proof}

We now establish the permanence properties for residual sets of minimal points that we shall use along the PI tower.

\begin{prop}\label{prop:permanence}
Let $\pi:(X,T,S)\to(Y,T',S')$ be a factor map between jointly minimal systems.
\begin{enumerate}[label=(\roman*)]
\item If $\operatorname{Min}(X,S)$ is residual in $X$, then
$\operatorname{Min}(Y,S')$ is residual in $Y$.
\item If $\pi:(X,S)\to(Y,S')$ is proximal and $\operatorname{Min}(Y,S')$
is residual in $Y$, then $\operatorname{Min}(X,S)$ is residual in $X$.
\item The conclusion of \textup{(ii)} also holds if $\pi:(X,S)\to(Y,S')$
is equicontinuous.
\item Suppose $(X,T,S)=\varprojlim_j(X_j,T_j,S_j)$ is the inverse limit of
a sequence of jointly minimal systems. If $\operatorname{Min}(X_j,S_j)$ is
residual in $X_j$ for each $j$, then $\operatorname{Min}(X,S)$ is residual in $X$.
\end{enumerate}
\end{prop}

\begin{proof}
(i) A factor map takes minimal points to minimal points. The map $\pi$ is
semiopen by joint minimality, so the assertion follows from
Lemma~\ref{semiopen-2}.

(ii) Apply Lemma~\ref{lem:lift} to $(Y,T',S')$ and denote the resulting
factor maps by
\[
 (Y,T',S')\ \xleftarrow{\ \theta\ }\ (Y^*,\widetilde T,\widetilde S)\
     \xrightarrow{\ \Psi\ }\ (Z,R,\id).
\]
Choose a nonempty closed jointly minimal subsystem $W$ of the fiber product
\[
 X\times_Y Y^*=\{(x,y^*)\in X\times Y^*:\pi(x)=\theta(y^*)\}
\]
under $T\times\widetilde T$ and $S\times\widetilde S$. Denote their
restrictions to $W$ by $T_W,S_W$, and the coordinate projections
by $\alpha:W\to X$ and $\beta:W\to Y^*$. Each is onto by joint minimality
of its range. The map $\beta$ is proximal for $S_W$ and $\widetilde S$.
Indeed, two points with the same $Y^*$-coordinate have $X$-coordinates
in the same $\pi$-fiber, and their $Y^*$-coordinates agree at every iterate.

We claim that $q=\Psi\circ\beta$ is $S_W$-irreducible. Let $H\subset W$
be closed and $S_W$-invariant with $q(H)=Z$. Then $\beta(H)=Y^*$ by
$\widetilde S$-irreducibility of $\Psi$. Given $u\in\operatorname{Min}(W,S_W)$,
choose $h\in H$ with $\beta(h)=\beta(u)$. By proximality of $\beta$ and
Lemma~\ref{min-dense}, $u\in\overline{\operatorname{Orb}_{S_W}(h)}\subset H$.
Joint minimality of $W$ makes these $u$ dense, so $H=W$.

Since $qS_W=q$, Lemma~\ref{irreducible} gives a dense $G_\delta$ set
$Z_0\subset Z$ over which every $q$-fiber is $S_W$-minimal.
Both $q$ and $\alpha$ are factor maps of jointly minimal systems and hence
are semiopen. Lemmas~\ref{semiopen-1} and~\ref{semiopen-2} give that
$\alpha(q^{-1}(Z_0))$ is residual in $X$. Every point in this image is
$S$-minimal.

(iii) An equicontinuous extension is distal. By \cite[Theorem 3]{Br70}, every point above an $S'$-minimal point is $S$-minimal (see also \cite[Chapter II, Lemma 1.2]{G76}). Hence
$\pi^{-1}(\operatorname{Min}(Y,S'))\subset\operatorname{Min}(X,S)$,
and the assertion follows from semiopenness of $\pi$ and Lemma~\ref{semiopen-1}.

(iv) Let $p_j:X\to X_j$ be the coordinate projections. Each $p_j$ is
semiopen, so
\[
 B=\bigcap_{j\ge1}p_j^{-1}\bigl(\operatorname{Min}(X_j,S_j)\bigr)
\]
is residual. For $x\in B$, choose a minimal subset $M$ of
$\overline{\operatorname{Orb}_S(x)}$. Its projection $p_j(M)$ equals
the minimal orbit closure of $p_j(x)$ for each $j$. Thus $M$ meets
every basic neighborhood of $x$, since such a neighborhood may be taken
to be a cylinder over a single stage. Hence $x\in M$.
\end{proof}

\subsection{Multiple minimality}

We return to the system $N_k(X)$. Recall that
\[
 N_k(X)=\overline{\bigcup_{n\in\Z}\tau_k^n\Delta_k(X)},
 \qquad \tau_k=T\times T^2\times\cdots\times T^k.
\]
With $\sigma_k=T\times\cdots\times T$ ($k$ factors), the system $(N_k(X),\sigma_k,\tau_k)$ is jointly minimal whenever $(X,T)$ is minimal, by Theorem~\ref{N_k-minmal}. We first describe how $N_k(X)$ behaves under extensions and inverse limits.

\begin{lemma}\label{lem:Nk-factor}
Let $\pi:(X,T)\to(Y,S)$ be a factor map between minimal systems and
let $k\in\N$. Its coordinatewise restriction
$\pi^{(k)}:N_k(X)\to N_k(Y)$ has the following properties.
\begin{enumerate}[label=(\roman*)]
\item It is onto and intertwines the corresponding maps $\sigma_k$ and $\tau_k$.
\item If $\pi$ is proximal, then $\pi^{(k)}$ is proximal for the $\tau_k$-actions.
\item If $\pi$ is equicontinuous, then $\pi^{(k)}$ is equicontinuous for the
$\tau_k$-actions.
\item If $(X,T)=\varprojlim_j(X_j,T_j)$ is the inverse limit of a sequence
of minimal systems, then $N_k(X)=\varprojlim_j N_k(X_j)$ under the natural
coordinate identification.
\end{enumerate}
\end{lemma}

\begin{proof}
(i) The product map sends $\tau_k^n\Delta_k(X)$ onto
$\tau_k^n\Delta_k(Y)$ for every $n\in\Z$. Taking closures gives
surjectivity, and equivariance follows coordinatewise.

(ii) For $1\le j\le k$, the map $\pi:(X,T^j)\to(Y,S^j)$ is proximal.
Indeed, for $\pi(x)=\pi(x')$ choose integers $n_i$ along which
$T^{n_i}x$ and $T^{n_i}x'$ converge to the same point. Pass to a
subsequence with $n_i=jm_i+r$ for some fixed $r$. Applying $T^{-r}$
shows that $T^{jm_i}x$ and $T^{jm_i}x'$ have a common limit.
Lemma~\ref{lem:prod-proximal} now applies to the product of these $k$
maps and to its restriction to $N_k(X)$.

(iii) In the maximum product metric, the relative equicontinuity estimate
for $\pi$ applies to each coordinate, with the same modulus for all
iterates $T^{jn}$, $1\le j\le k$ and $n\in\Z$.

(iv) The natural map to the inverse limit is injective. By (i) its image
projects onto $N_k(X_j)$ for each $j$, so it meets every nonempty basic
cylinder in the inverse limit. Its image is compact and therefore closed.
\end{proof}

Recall that a strictly PI system is obtained from the one-point system by a countable ordinal tower of proximal or equicontinuous extensions, with inverse limits at limit ordinals. Every minimal PI system is a proximal factor of a strictly PI system.

\begin{proof}[Proof of Theorem~\ref{main3}]
Fix $k\in\N$. For every minimal system $Y$, the two generators of $N_k(Y)$
act jointly minimally by Theorem~\ref{N_k-minmal}. Along a strict PI tower,
start with the one-point system. At a successor stage use
Lemma~\ref{lem:Nk-factor}(ii) or (iii) and Proposition~\ref{prop:permanence}(ii)
or (iii), according as the extension is proximal or equicontinuous.
At a nonzero limit stage choose an increasing cofinal sequence of earlier
stages and apply part (iv) of both results. Such a sequence exists since
the tower is countable. By transfinite induction,
$\operatorname{Min}(N_k(Y),\tau_k)$ is residual for every strictly PI system $Y$.
A minimal PI system $X$ is a factor of a strictly PI system by a proximal
map. Its induced map onto $N_k(X)$ is a factor map for both generators,
so Proposition~\ref{prop:permanence}(i) gives the assertion for $X$.
\end{proof}

To pass from $N_k(X)$ to the diagonal, we first describe the fiber $N_k[x]$ over the first coordinate. Recall that
\[
 \rho_k=\sigma_k^{-1}\tau_k=\id\times T\times\cdots\times T^{k-1}
\]
on $X^k$, with $\rho_1=\id$.

\medskip

The following fact is known (see \cite{WXY25}), for completeness we provide a proof.

\begin{theorem}\label{N_k[x]}
Let $(X,T)$ be minimal and $k\in\N$. There is a dense $G_\delta$ set
$\Omega_k\subset X$ such that for every $x\in\Omega_k$,
\[
 N_k[x]=\overline{\operatorname{Orb}_{\rho_k}(x^{(k)})}.
\]
\end{theorem}

\begin{proof}
Write $C_k(x)=\overline{\operatorname{Orb}_{\rho_k}(x^{(k)})}$.
The map $x\mapsto C_k(x)$ is lower semicontinuous as a map into $2^{X^k}$.
Indeed, if an open set meets $C_k(x)$, then it contains
$\rho_k^n x^{(k)}$ for some $n\in\Z$ and hence contains
$\rho_k^n y^{(k)}$ for all $y$ sufficiently close to $x$.
By Theorem~\ref{semi-cout} the continuity set $\Omega_k$ is dense $G_\delta$.

The first coordinate is fixed by $\rho_k$, so $C_k(x)\subset N_k[x]$.
For $x\in\Omega_k$ and $z\in N_k[x]$, take points $x_i\in X$ and
$n_i\in\Z$ such that $\rho_k^{n_i}x_i^{(k)}\to z$. The first coordinates
give $x_i\to x$. Thus $C_k(x_i)\to C_k(x)$ in the Hausdorff metric,
and $z\in C_k(x)$.
\end{proof}

The following proposition transfers residuality of the $\tau_k$-minimal points from $N_k(X)$ to the diagonal.

\begin{prop}\label{prop:transfer}
Let $(X,T)$ be minimal and let $k\in\N$. If the $\tau_k$-minimal points are residual in $N_k(X)$, then
\[
 \operatorname{Min}_k(X)=\{x\in X:x^{(k)}\text{ is }\tau_k\text{-minimal}\}
\]
is residual in $X$.
\end{prop}

\begin{proof}
For $(x_0,\ldots,x_k)\in N_{k+1}(X)$ put
\[
 \pi(x_0,\ldots,x_k)=x_0,\qquad
 \phi(x_0,\ldots,x_k)=(x_1,\ldots,x_k).
\]
Both maps are onto $X$ and $N_k(X)$, respectively. Indeed,
$\rho_{k+1}^n x^{(k+1)}=(x,\tau_k^n x^{(k)})$ for every $n\in\Z$.
They induce factor maps
\[
 (X,T,\id)\ \xleftarrow{\ \pi\ }\
 (N_{k+1}(X),\sigma_{k+1},\rho_{k+1})\
 \xrightarrow{\ \phi\ }\ (N_k(X),\sigma_k,\tau_k).
\]
Since $\rho_{k+1}=\sigma_{k+1}^{-1}\tau_{k+1}$, the pair of generators
in the middle generates the same action as $\sigma_{k+1},\tau_{k+1}$.
All three systems are thus jointly minimal, and both maps are semiopen.

Choose a dense $G_\delta$ subset $D\subset N_k(X)$ of $\tau_k$-minimal points.
By Lemma~\ref{semiopen-1}, $\phi^{-1}(D)$ is residual in $N_{k+1}(X)$.
Lemma~\ref{semiopen-2} gives a residual set $X_0\subset X$ such that
$\phi^{-1}(D)\cap\pi^{-1}(x)$ is residual in $\pi^{-1}(x)$ for every
$x\in X_0$. For $x\in X_0\cap\Omega_{k+1}$, Theorem~\ref{N_k[x]} gives
\[
 \pi^{-1}(x)=\{x\}\times L_k(x),\qquad
 L_k(x)=\overline{\operatorname{Orb}_{\tau_k}(x^{(k)})}.
\]
It follows that $D\cap L_k(x)$ is residual in $L_k(x)$.
The points with dense $\tau_k$-orbit in $L_k(x)$ also form a dense
$G_\delta$ set. Indeed, they form a $G_\delta$ set by the countable
basis criterion, and this set contains the orbit of $x^{(k)}$.
The two residual sets intersect in the compact Baire space $L_k(x)$.
A point in their intersection is minimal and has orbit closure $L_k(x)$.
Hence $L_k(x)$ is minimal, and in particular $x^{(k)}$ is $\tau_k$-minimal.
\end{proof}

\begin{proof}[Proof of Corollary~\ref{main4}]
Theorem~\ref{main3} and Proposition~\ref{prop:transfer} show that $\operatorname{Min}_k(X)$ is residual in $X$ for each $k\in\N$. The set of multiply minimal points is $\bigcap_{k\geq1}\operatorname{Min}_k(X)$ and hence is residual.
\end{proof}


\begin{thebibliography}{99}

\bibitem{AG98}
E. Akin and E. Glasner, \emph{Topological ergodic decomposition and homogeneous flows}, in: Topological Dynamics and Applications (Minneapolis, MN, 1995), Contemp. Math. \textbf{215}, Amer. Math. Soc., Providence, RI, 1998, 43--52.


\bibitem{A88}
J. Auslander, \emph{Minimal flows and their extensions}, North-Holland Math. Stud. \textbf{153}, North-Holland, Amsterdam, 1988.

\bibitem{B71}
K. Berg, \emph{Quasi-disjointness in ergodic theory}, Trans. Amer. Math. Soc. \textbf{162} (1971), 71--87.

\bibitem{B72}
K. Berg, \emph{Quasi-disjointness, products and inverse limits}, Math. Systems Theory \textbf{6} (1972), 123--128.

\bibitem{Br70}
I. U. Bronshtein, \emph{Distal extensions of minimal transformation groups}, Siberian Math. J. \textbf{11} (1970), 897--911.

\bibitem{CS22}
F. Cai and S. Shao, \emph{Topological characteristic factors and independence along arithmetic progressions}, Israel J. Math. \textbf{249} (2022), 259--308.

\bibitem{EGS75}
R. Ellis, S. Glasner and L. Shapiro, \emph{Proximal-isometric (PI) flows}, Adv. Math. \textbf{17} (1975), 213--260.

\bibitem{Fort51}
M. K. Fort, Jr., \emph{Points of continuity of semi-continuous functions}, Publ. Math. Debrecen \textbf{2} (1951), 100--102.



\bibitem{F63}
H. Furstenberg, \emph{The structure of distal flows}, Amer. J. Math. \textbf{85} (1963), 477--515.

\bibitem{F67}
H. Furstenberg, \emph{Disjointness in ergodic theory, minimal sets, and a problem in Diophantine approximation}, Math. Systems Theory \textbf{1} (1967), 1--49.

\bibitem{F77}
H. Furstenberg, \emph{Ergodic behavior of diagonal measures and a theorem of Szemer\'edi on arithmetic progressions}, J. Analyse Math. \textbf{31} (1977), 204--256.

\bibitem{F81}
H. Furstenberg, \emph{Poinc\'are recurrence and number theory}, Bull. Amer. Math. Soc. (N.S.) \textbf{5} (1981), 211--234.

\bibitem{FW78}
H. Furstenberg and B. Weiss, \emph{Topological dynamics and combinatorial number theory}, J. Analyse Math. \textbf{34} (1978), 61--85.

\bibitem{G75}
S. Glasner, \emph{A metric minimal flow whose enveloping semigroup contains finitely many minimal ideals is PI}, Israel J. Math. \textbf{22} (1975), 87--92.

\bibitem{G76}
S. Glasner, \emph{Proximal flows}, Lecture Notes in Math. \textbf{517}, Springer-Verlag, Berlin--Heidelberg, 1976.

\bibitem{G94}
E. Glasner, \emph{Topological ergodic decompositions and applications to products of powers of a minimal transformation}, J. Anal. Math. \textbf{64} (1994), 241--262.

\bibitem{G03}
E. Glasner, \emph{Ergodic theory via joinings}, Mathematical Surveys and Monographs 101, American Mathematical Society, Providence, RI, 2003.

\bibitem{GT21}
E. Glasner, T. Tsankov, B. Weiss and A. Zucker, \emph{Bernoulli disjointness}, Duke Math. J. \textbf{170} (2021), no. 4, 615--651.

\bibitem{HSXY}
W. Huang, S. Shao, H. Xu and X. Ye, \emph{On systems disjoint from all minimal systems}, to appear in Trans. Amer. Math. Soc.

\bibitem{HSY20}
W. Huang, S. Shao and X. Ye, \emph{An answer to Furstenberg's problem on topological disjointness}, Ergodic Theory Dynam. Systems \textbf{40} (2020), no. 9, 2467--2481.

\bibitem{HSY22}
W. Huang, S. Shao and X. Ye, \emph{Multiply minimal points for the product of iterates}, Israel J. Math. \textbf{251} (2022), no. 2, 541--565.

\bibitem{HY05}
W. Huang and X. Ye, \emph{Dynamical systems disjoint from any minimal systems}, Trans. Amer. Math. Soc. \textbf{357} (2005), no. 2, 669--694.

\bibitem{K66}
K. Kuratowski, \emph{Topology, Vol. I}, Academic Press, New York, and PWN, Warsaw, 1966.

\bibitem{K68}
K. Kuratowski, \emph{Topology, Vol. II}, Acad. Press, New York, N.Y., 1968.

\bibitem{KU32}
C. Kuratowski and S. Ulam, \emph{Quelques propri{\'e}t{\'e}s topologiques du produit combinatoire}, Fund. Math. \textbf{19} (1932), 247--251.

\bibitem{LO26}
Z. Lin and K. Ouyang, \emph{Minimal PI-systems with all points multiply minimal}, Nonlinearity \textbf{39} (2026), 035010.

\bibitem{Mc76}
D. C. McMahon, \emph{Weak mixing and a note on a structure theorem for minimal transformation groups}, Illinois J. Math. \textbf{20} (1976), 186--197.

\bibitem{MRR23} J. Moreira, F. K. Richter, D. Robertson, \emph{Disjointness for measurably distal group actions and appli
cations}. Ergodic Theory Dynam. Systems.  {\bf 43} (2023), no. 6, 1952-1979.

\bibitem{O19}
P. Oprocha, \emph{Double minimality, entropy and disjointness with all minimal systems}, Discrete Contin. Dyn. Syst. \textbf{39} (2019), no. 1, 263--275.

\bibitem{P70}
K. Petersen, \emph{Disjointness and weak mixing of minimal sets}, Proc. Amer. Math. Soc. \textbf{24} (1970), 278--280.

\bibitem{V85}
J. C. S. P. van der Woude, \emph{Characterizations of (H)PI extensions}, Pacific J. Math. \textbf{120} (1985), 453--467.

\bibitem{V70}
W. A. Veech, \emph{Point-distal flows}, Amer. J. Math. \textbf{92} (1970), 205--242.

\bibitem{V77}
W. A. Veech, \emph{Topological dynamics}, Bull. Amer. Math. Soc. \textbf{83} (1977), 775--830.

\bibitem{WXY25}
Q. Wu, H. Xu and X. Ye, \emph{On structure theorems and non-saturated examples}, Commun. Math. Stat. \textbf{13} (2025), 649--685.

\bibitem{XY22}
H. Xu and X. Ye, \emph{Disjointness with all minimal systems under group actions}, to appear in Israel J. Math. arXiv: 2212.07830.

\bibitem{XY26}
H. Xu and X. Ye, \emph{Quasi-disjointness in topological dynamics}, J. Differential Equations \textbf{486} (2027), 114760. 

\end{thebibliography}
\end{document}